\documentclass[11pt,a4paper]{article}
\usepackage[margin=25.4mm]{geometry}
\usepackage{amsmath,amssymb,amsthm,graphicx,booktabs,placeins}
\usepackage[colorlinks=true,allcolors=blue]{hyperref}
\newtheorem{theorem}{Theorem}
\newtheorem{proposition}{Proposition}
\newtheorem{corollary}{Corollary}
\newcommand{\R}{\mathbb R}
\newcommand{\one}{\mathbf1}
\newcommand{\Q}{\mathcal Q_A}
\title{\bfseries Trimmed Multivariate Tail Product-Limit Processes under Random Right Censoring}
\author{Abdelhakim Necir\\Laboratory of Applied Mathematics, University of Biskra, Algeria\\\href{https://orcid.org/0009-0007-3897-6382}{ORCID: 0009-0007-3897-6382}}
\date{}
\begin{document}
\maketitle
\begin{abstract}
We establish weighted Gaussian limits for directional tail product-limit processes under componentwise random right censoring and a single joint-tail regular variation condition on each independent latent vector. Compact convergence, marked-tail regularity and radial probability bands extend Nelson--Aalen and Kaplan--Meier limits to unbounded cones. We identify the sharp weight boundary and obtain conditional Gaussian multiplier inference, direction-dependent trimming and a common norm-based observable radius. We cover weak, critical and strong radial censoring, derive a second-order bias corollary and a scalar boundary limit for exact Pareto models. Paired simulations compare trimming domains; an exploratory Hurricane Ian application illustrates directional censoring heterogeneity.
\end{abstract}
\section{Introduction}
Contractual limits on different types of insurance indemnities may hide the largest joint losses. Our objective is to estimate joint survival probabilities over increasingly extreme directions despite componentwise censoring.

Weighted empirical-process results of Einmahl \cite{einmahl1989,einmahl1997}, Einmahl and Koning \cite{einmahlkoning} under random censoring, and Einmahl et al.\ \cite{edhl} for uncensored tail copulas motivate our topology, but do not address componentwise-censored directional product limits.

Meraghni, Necir and Soltane (MNS) \cite{mns} derive a weighted univariate Nelson--Aalen tail approximation under weak censoring and a second-order condition. Bladt and \O hlenschl\ae ger \cite{bo} establish extreme product-limit functional limits and tail goodness-of-fit tests. Our immediate starting point is Bladt's \cite{bladt} reduction of componentwise censoring to ordinary right censoring for each direction. Bladt establishes functional weak convergence at the square root of the effective joint-tail count.

Can these compact limits extend to a noncompact cone, where the joint risk set becomes sparse, and what weight is necessary? We:
\begin{enumerate}
\item obtain weighted process convergence on an unbounded cone under joint-tail regular variation, deriving compact convergence and the required radial bounds, with a sharp power boundary for the Gaussian limit;
\item transfer the result between Nelson--Aalen and Kaplan--Meier estimators and quantify a sufficient rate for negligible multiplicative threshold estimation;
\item prove weighted conditional Gaussian multiplier convergence leading to simultaneous confidence bands and risk-set-based calibration.
\end{enumerate}
The directional reduction and compact influence representation are inherited from Bladt, not new estimators. Our contribution concerns weighted topology and risk-set localization, not Box--Cox functional damping \cite{bww}. Sharpness refers to membership of the Gaussian limit in the weighted space, not a minimax lower bound. We derive the compact input and marked regularity under joint-tail regular variation and cover all three censoring regimes.

\section{Model and assumptions}
Let $d\ge2$ and $1\le A<\infty$ be fixed. We observe $n$ i.i.d. copies of $(Z,\delta)$, where $Z_j=X_j\wedge C_j$ and $\delta_j=1\{X_j\le C_j\}$, with independent positive latent vectors $X,C\in\R^d$. Assume continuous coordinate margins of both vectors. Use deterministic thresholds $u_{j,n}=b_n w_j$, where $b_n\to\infty$ and $w_j>0$ are fixed scale factors. Equivalently absorb the factors $w_j$ into the coordinate units and use a common threshold. Put
\[
 p_n(q)=P(X_j>u_{j,n}q_j,\ \forall j),\quad c_n(q)=P(C_j>u_{j,n}q_j,\ \forall j).
\]
Write $a_n=p_n(\one)c_n(\one)$, assume $a_n\to0$ and $na_n\to\infty$, and set $r_n=\sqrt{na_n}$, $F_n^\circ=p_n/p_n(\one)$ and $G_n^\circ=c_n/c_n(\one)$. Define $W_i(q)=\min_j Z_{ij}/(u_{j,n}q_j)$ and let $\Delta_i(q)$ be the maximum event mark among minimizing coordinates. Indeed, if
\[
 T_i(q)=\min_j\frac{X_{ij}}{u_{j,n}q_j},\qquad
 D_i(q)=\min_j\frac{C_{ij}}{u_{j,n}q_j},
\]
then $W_i(q)=T_i(q)\wedge D_i(q)$ and $\Delta_i(q)=1\{T_i(q)\le D_i(q)\}$, by the directional reduction of \cite{bladt}. The two radii are independent for each fixed $q$; dependence across directions is retained throughout. With $Y(v;q)=\sum_i1\{W_i(q)\ge v\}$ and $N(v;q)=\sum_i\Delta_i(q)1\{W_i(q)\le v\}$, define
\[
 \widetilde p_n(q)=\exp\{-\int_{(0,1]}dN(v;q)/Y(v;q)\}.
\]
The risk $Y$ includes observations at the jump time. A zero failure increment contributes zero (even when $Y=0$). The Kaplan--Meier estimator $\widetilde p_n^{KM}$ is the product of $1-\Delta N(v;q)/Y(v;q)$ over distinct failure times $0<v\le1$. Ratios with a zero reference estimate may be set to zero on exceptional samples; their probability tends to zero. We use the fixed-aperture cone
\[
 \Q=\{q\ge\one:\max_j q_j/\min_j q_j\le A\},
 \qquad \|f\|_\tau=\sup_{q\in\Q}\|q\|_\infty^{-\tau}|f(q)|.
\]
Here $q\ge\one$ is componentwise and $\|q\|=\|q\|_\infty$ throughout. Denote the space of functions with finite weighted norm by $\ell^\infty_\tau(\Q)$. Weak convergence and probability bounds in uniform spaces are understood in the outer sense where needed.

\paragraph{Joint-tail regular variation (R).}
In the fixed coordinate units, write $S_V(t;q)=P(V_j>w_jtq_j,\ \forall j)$ for $V=X,C$. For every $q\in(0,\infty)^d$, assume
\begin{equation}\label{eq:R}
 \frac{S_V(t;q)}{S_V(t;\one)}\longrightarrow L_V(q)\in(0,\infty)
 \quad(t\to\infty),\qquad L_V(2\one)<1.
\end{equation}
This is a joint exceedance condition on the positive orthant, not merely regular variation of individual margins. No pure-power diagonal bound, compact process limit or marked-tail convergence is imposed.

\subsection{Consequences of joint-tail regular variation}\label{sec:regularity}
\paragraph{Homogeneity and power bounds.}
Factor the survival ratio at $t sq$ through $t s\one$. Equation~\eqref{eq:R} yields $L_V(sq)=L_V(s\one)L_V(q)$. The positive, nonincreasing function $s\mapsto L_V(s\one)$ is multiplicative, hence equals $s^{-\rho}$ with $\rho>0$ by $L_V(2\one)<1$. Write $F^\circ=L_X$, $G^\circ=L_C$ with degrees $-\alpha,-\beta$, respectively, where $\alpha,\beta>0$ and $F^\circ(\one)=G^\circ(\one)=1$. Set $\kappa=\alpha+\beta$, $h=(\beta-\alpha)/2$ and $p_*=\alpha/\kappa$. Monotonicity and homogeneity sandwich $L_V(q')$ between $(1\pm\delta)^{-\rho}L_V(q)$ when $(1-\delta)q\le q'\le(1+\delta)q$; thus $L_V$ is continuous. A finite rectangular grid and monotone bracketing then give local uniform convergence of $F_n^\circ,G_n^\circ$.

On the enlarged cone $\min q_j\ge1/2$, $\max q_j/\min q_j\le2A$, for every sufficiently small $\omega>0$ and all large $n$,
\begin{equation}\label{eq:potter}
 C^{-1}\|q\|^{-\alpha-\omega}\le F_n^\circ(q)\le C\|q\|^{-\alpha+\omega},
 \qquad C^{-1}\|q\|^{-\beta-\omega}\le G_n^\circ(q)\le C\|q\|^{-\beta+\omega}.
\end{equation}
Indeed $S_V(t;\one)\in RV_{-\rho}$: for large $t$, the ratio $S_V(2t;\one)/S_V(t;\one)$ lies between $2^{-\rho-\omega}$ and $2^{-\rho+\omega}$. Iterate along dyadic radii and interpolate by monotonicity, then sandwich $S_V(b_n;q)$ by diagonal tails at $b_n\|q\|$ and $b_n\|q\|/(2A)$. Bounded radii are handled by local uniform convergence. For every fixed $0<c<L<\infty$, $S_V(ta;\one)/S_V(t;\one)$ is bounded above and below uniformly in $a\in[c,L]$, $t>0$: use regular variation at large $t$ and positivity and monotonicity for bounded $t$. Thus for any fixed positive angular rectangle $K_*$,
\begin{equation}\label{eq:angular}
 P(W(su)\ge v)\asymp P(W(s\one)\ge v),\qquad u\in K_*,\ s,v>0,
\end{equation}
by independence and the diagonal sandwich. The same comparison holds for the common risk envelope at the componentwise lower corner of $K_*$. Unlike exact power bounds, \eqref{eq:potter} allows arbitrary slowly varying factors. For example, a diagonal tail proportional to $t^{-\alpha}\log t$ at large $t$ has normalized tail ratio $s^{-\alpha}\log(b_ns)/\log b_n$, for which a global upper bound of exact order $s^{-\alpha}$ is false.

\paragraph{Marked-tail regularity.}
Let $\mu_{X,n}$ be the law of $(X_j/u_{j,n})_j$ divided by $p_n(\one)$, and define $\mu_{C,n}$ analogously. On the compactified rectangles $E_c=[c,\infty]^d$, $c>0$, these finite measures converge weakly to $\mu_X,\mu_C$. To see this, use bounded total mass and subsequences on $E_c$. For $q>c\one$, the open and closed upper rectangles have the same limiting mass $L_V(q)$ by squeezing their boundaries with $q\pm\delta\one$ and continuity of $L_V$. Letting $q\downarrow c\one$ recovers the entire limiting mass $L_V(c\one)$, so the lower boundary has no mass. Upper rectangles determine the limit uniquely by inclusion-exclusion. The restrictions are consistent as $c$ varies; the resulting measures on $(0,\infty]^d$ are homogeneous of degrees $-\alpha,-\beta$, as follows from the upper-rectangle masses. Independence gives weak convergence of the normalized joint latent law on $E_c\times E_c$ to $\mu_X\otimes\mu_C$.

Let $\nu$ be the image measure of $\mu_X\otimes\mu_C$ under $(x,y)\mapsto(x\wedge y,(1\{x_j\le y_j\})_j)$, homogeneous of degree $-\kappa$ under scaling of the observed coordinates (marks unchanged). It is finite on every $E_c$ times the mark space, with mass $F^\circ(c\one)G^\circ(c\one)$. The value of a mark at $x_j=y_j=\infty$ is immaterial to every finite directional minimum. In fact the radial maps $T(q)=\min_j x_j/q_j$ and $D(q)=\min_j y_j/q_j$ have tails $F^\circ(q)t^{-\alpha}$ under $\mu_X$ and $G^\circ(q)t^{-\beta}$ under $\mu_C$, respectively, so both are finite almost everywhere on each latent rectangle. Their finite positive boundaries have zero mass; by Fubini the equality $T(q)=D(q)$ also has product measure zero. Hence the risk indicators $1\{W(q)\ge v\}$ and marked increments $\Delta(q)1\{v_1<W(q)\le v_2\}$, expressed through $T,D$, are continuous off null sets, jointly in the latent point and finite positive indices, except at those boundaries.

For each compact $K\subset(0,\infty)^d$ and endpoints in $[\epsilon,1]$, $\epsilon>0$, all these indicators are supported on a common $E_c\times E_c$ in latent space, for $c<\epsilon\min_{q\in K,j}q_j$. Along any converging sequence of indices their products converge at all limiting latent points off the null boundaries, even for converging latent points. Weak convergence of the finite product measures (or a Skorokhod coupling after normalizing their masses) therefore gives convergence of integrals along the moving indices. Compactness gives uniform convergence:
\begin{equation}\label{eq:marked}
 \sup_{f,g}\left|a_n^{-1}P_n^{\rm law}(fg)-\nu(fg)\right|\longrightarrow0.
\end{equation}
Here $P_n^{\rm law}$ is the law of $((Z_j/u_{j,n})_j,\delta)$, not the empirical measure; $f,g$ range over the indicated classes, with $W(q)=\min_j z_j/q_j$ for a standardized observation $z$. Dominated convergence gives continuity of their limiting $L^2(\nu)$ semimetrics. No assumption excluding mass at individual infinite coordinates is needed for these directional classes. In particular the homogeneous limiting risk and failure measures are, by the independent radial tails,
\[
 H(v;q)=F^\circ(q)G^\circ(q)v^{-\kappa},\qquad
 dH_1(v;q)=\alpha F^\circ(q)G^\circ(q)v^{-\kappa-1}dv.
\]

\subsection{Examples}\label{sec:examples}
\paragraph{Pareto radii and bounded angles.}
Let $X=R_X S_X$, $C=R_C S_C$, with independent pairs, Pareto radii of exponents $\alpha,\beta$ independent of their angles, and angular supports in $[\ell,L]^d$, $0<\ell<L<\infty$. For common scales $w_j=1$, set $m_X(q)=E[(\max_j q_j/S_{X,j})^{-\alpha}]$ and define $m_C$ analogously. Conditioning on angles gives $p_n(q)=b_n^{-\alpha}m_X(q)$ and $c_n(q)=b_n^{-\beta}m_C(q)$ for large $n$ uniformly on fixed positive compacts and over $q\ge\one/2$. Thus $F^\circ=m_X/m_X(\one)$, $G^\circ=m_C/m_C(\one)$ and (R) holds. For example, independently choose each angle to be $(1,2)$ or $(2,1)$ with probability $1/2$. Then $m_X(\one)=1$ and $m_X(q)=(\max(q_1,q_2/2)^{-\alpha}+\max(q_1/2,q_2)^{-\alpha})/2$; the coordinates are dependent despite discrete angles. More generally, the same normalized limits hold if the radial survivals are $t^{-\alpha}\ell_X(t)$ and $t^{-\beta}\ell_C(t)$ for positive slowly varying functions $\ell_X,\ell_C$. Indeed, the arguments $\max_j q_j/S_{V,j}$ range over a fixed positive compact for fixed $q$, and the uniform convergence of radial regular variation on compact intervals gives the limiting angular averages by conditioning. This is an example of (R) beyond exact Pareto tails; the boundary CLT in Theorem~\ref{th:boundary} is not asserted for these more general radii.

\paragraph{Independent Pareto coordinates.}
When all $2d$ coordinates are independent Pareto with exponents $\alpha_j,\beta_j>0$, set $\alpha=\sum_j\alpha_j$, $\beta=\sum_j\beta_j$. For common scales, $a_n=b_n^{-\kappa}$ and $F^\circ(q)=\prod_j q_j^{-\alpha_j}$, $G^\circ(q)=\prod_j q_j^{-\beta_j}$. The exact tails verify (R); each $Z_j$ is Pareto with exponent $\alpha_j+\beta_j$, independent of its Bernoulli mark of success probability $\alpha_j/(\alpha_j+\beta_j)$. The radial event fraction is $p_*=\alpha/\kappa$.

\paragraph{Survival Clayton.}
For $x_j\ge1$, a survival function $(\sum_j x_j^{\alpha\theta}-d+1)^{-1/\theta}$ with $\theta>0$ has normalized limit $(d^{-1}\sum_j q_j^{\alpha\theta})^{-1/\theta}$ at common thresholds, and diagonal tail asymptotic to $d^{-1/\theta}t^{-\alpha}$. This verifies (R), also for the analogous censoring model or independent Pareto censoring coordinates used in the simulations.

\subsection{Compact Gaussian convergence}\label{sec:compactproof}
\begin{proposition}\label{prop:compact}
Under (R), on each fixed compact $K\subset(0,\infty)^d$,
\[
 r_n(\widetilde p_n-p_n)/p_n(\one)\Rightarrow Z
 \quad\text{in }\ell^\infty(K),\qquad
 Z(q)=F^\circ(q)V(\xi_q),
\]
where $V$ is isonormal on $L^2(\nu)$ and, writing $J(q)=F^\circ(q)G^\circ(q)$,
\[
 \xi_q=\frac{p_*(1\wedge W(q))^\kappa-\Delta(q)W(q)^\kappa1\{W(q)\le1\}}{J(q)}.
\]
The Gaussian limit has continuous compact paths. In particular, $\xi_q\in L^2(\nu)$ and $\nu(\xi_q^2)=p_*/J(q)$, so $\operatorname{Var}Z(q)=p_*F^\circ(q)/G^\circ(q)$.
\end{proposition}
\begin{proof}
Put $H_n(v;q)=P(W(q)\ge v)$, $H_{1,n}(v;q)=P(W(q)\le v,\Delta(q)=1)$, $\widehat H_n=Y/n$ and $\widehat H_{1,n}=N/n$. Fix $\epsilon\in(0,1)$. By \eqref{eq:marked}, on $[\epsilon,1]\times K$, $h_n=H_n/a_n\to H$ uniformly and the cumulative increments of $H_{1,n}/a_n$ converge uniformly to those of $H_1$.
Define the normalized centered empirical processes on $[\epsilon,1]\times K$ by
\[
 U_n(v;q)=\frac{r_n}{a_n}(\widehat H_n-H_n)(v;q),\qquad
 B_n(v;q)=\frac{r_n}{a_n}
 (\widehat H_{1,n}-H_{1,n})((\epsilon,v];q).
\]

\paragraph{Truncated empirical central limit theorem.}
The risk and marked increment indicators
\[
 R_{v,q}=1\{W(q)\ge v\},\quad
 D_{v,q}=\Delta(q)1\{\epsilon<W(q)\le v\}
\]
form a bounded VC class (Section 6.1). Their common risk envelope $E_\epsilon=\{\min_j z_j\ge\epsilon\min_{q\in K,j}q_j\}$ has probability $a_n(c_\epsilon+o(1))$ with $0<c_\epsilon<\infty$ by (R). The triangular array Lindeberg condition holds since $r_n\to\infty$ and the indicators are bounded; by \eqref{eq:marked} the limiting covariance is $\nu(fg)$ (the centered product term divided by $a_n$ vanishes). For tightness condition on the envelope count $L_n$, which is asymptotic in probability to $na_nc_\epsilon$. Given $L_n=m$, the enclosed observations are i.i.d. with law $Q_n=P_n^{\rm law}(\cdot\mid E_\epsilon)$. The empirical bridge on the class has uniformly polynomial VC covering bounds, including those of its squared differences. Write $\rho(f,g)^2=\nu((f-g)^2)$. By \eqref{eq:marked}, for pairs with $\rho(f,g)\le\delta$, the supremum of $Q_n(f-g)^2$ is at most $C\delta^2+o(1)$. The empirical squared radius of this class of differences has expectation at most $C\delta^2+o(1)+O(m^{-1/2})$ by the bounded VC maximal inequality. Symmetrization and the conditional entropy integral up to that empirical radius (bounded by $C\int_0^{r}\sqrt{\log(C/u)}\,du$ for radius $r$) give asymptotic equicontinuity, first $m,n\to\infty$, then $\delta\downarrow0$. This bound is uniform for $m$ tending to infinity, so applies to $L_n$. Specifically, with $\pi_n=P_n^{\rm law}(E_\epsilon)$, the scaled centered sum of any indicator $f$ decomposes exactly as
\[
 \frac1{r_n}\sum_{i=1}^n(f_i-P_n^{\rm law}f)
 =\frac{\sqrt{L_n}}{r_n}\,\mathbb G_{L_n,Q_n}(f)
   +\frac{L_n-n\pi_n}{r_n}Q_nf ,
\]
where $\mathbb G_{m,Q_n}$ is the ordinary conditional empirical bridge. The first coefficient is tight, and the binomial count coefficient is tight by its variance bound. Cauchy--Schwarz and the uniform convergence of $Q_n(f-g)^2$ give the needed equicontinuity of the second term. This proves joint convergence $(U_n,B_n)\Rightarrow(V(R_{v,q}),V(D_{v,q}))$ in the compact-index uniform spaces. Continuity of the limiting semimetrics and the same entropy integral yield continuous Gaussian versions.

\paragraph{Uniform linearization away from zero.}
Use $\widehat h=\widehat H_n/a_n$ and $d\widehat g=d\widehat H_{1,n}/a_n$ on $(\epsilon,1]$. The positive $h_n,H$ are bounded away from zero uniformly, and $\|\widehat h-h_n\|_\infty=O_P(r_n^{-1})$. For the population and empirical hazards $\Lambda_n,\widehat\Lambda_n$, write $E_{n,\epsilon}$ for $\widehat\Lambda_n-\Lambda_n$ restricted to $(\epsilon,1]$. Then
\[
 r_n E_{n,\epsilon}(q)=
 \int_{(\epsilon,1]}\frac{dB_n(v;q)}{h_n(v;q)}
 -\int_{(\epsilon,1]}\frac{U_n(v;q)}{h_n(v;q)\widehat h(v;q)}\,d\widehat g(v;q).
\]
The reciprocal $h_n^{-1}$ is monotone, has uniformly bounded variation and converges uniformly to $H^{-1}$. Integration by parts in the first term replaces it by $H^{-1}$: approximate $B_n$ by radial step functions on a fixed fine partition, using its stochastic equicontinuity and the bounded variation of both reciprocals, then pass to the limit on the partition. In the second term replace $h_n\widehat h$ by $H^2$ by uniform convergence and tightness of $U_n$. The same step approximation of $U_n/H^2$ replaces $d\widehat g$ by $dH_1$, since the integrators are positive, their totals bounded and their cumulative increments converge uniformly. Consequently
\[
 r_n E_{n,\epsilon}\Rightarrow
 -V(\xi_{q,\epsilon}),\qquad
 \xi_{q,\epsilon}=
 \int_{(\epsilon,1]}\frac{R_{v,q}}{H(v;q)^2}\,dH_1(v;q)
 -\frac{\Delta(q)1\{\epsilon<W(q)\le1\}}{H(W(q);q)}.
\]

\paragraph{Removal of the lower truncation.}
Apply the probability-band estimates of Section 6.1 to $(0,\epsilon]$ with initial diagonal risk $b_\epsilon=P(W(\one)\ge\epsilon)$ and the fixed compact $K$ in place of the angular rectangle. The required comparison for this compact is \eqref{eq:angular}. The estimates give an event with complement probability $O((nb_\epsilon)^{-1/2})$ on which the expected uniform absolute omitted hazard difference is bounded by $C(nb_\epsilon)^{-1/2}$ (expectation with the event indicator). Since $b_\epsilon/a_n\to\epsilon^{-\kappa}$,
\[
 \limsup_{n\to\infty}P^*\left(
 r_n\sup_{q\in K}|(\widehat\Lambda_n-\Lambda_n)_{(0,\epsilon]}(q)|>\eta
 \right)\le C\eta^{-1}\epsilon^{\kappa/2}.
\]
By independence and continuity, $dH_{1,n}(v;q)=P(D(q)\ge v)P(T(q)\in dv)$ and $H_n(v;q)=P(D(q)\ge v)P(T(q)\ge v)$. Hence the population hazard on $(0,1]$ is exactly $-\log p_n(q)$. For the Gaussian integrals the analogous bound follows on dyadic radial intervals $(v,2v]$: the VC maximal bound for an isonormal process with support of measure $O(v^{-\kappa})$ is $O(v^{-\kappa/2})$ in expected supremum. Integration by parts against $H^{-1}$, and the total mass of $H^{-2}dH_1$ on the interval, each introduce a factor $O(v^\kappa)$. Summation over dyadic intervals below $\epsilon$ gives an expected supremum bound $C\epsilon^{\kappa/2}$. In particular the truncated Gaussian integrals converge in uniform norm (in $L^1$, and along dyadic truncations almost surely) to continuous compact paths. Direct integration identifies their $L^2(\nu)$ influence as
\[
 \xi_q=\frac{p_*(1\wedge W(q))^\kappa-
 \Delta(q)W(q)^\kappa1\{W(q)\le1\}}{J(q)}.
\]
For each $q$, the radial mass has density $\kappa J(q)v^{-\kappa-1}dv$ with event fraction $p_*$. Squaring the influence and integrating below and above one gives $\nu(\xi_q^2)=[p_*(1-p_*)+p_*^2]/J(q)=p_*/J(q)$. Convergence together yields $-r_n(\widehat\Lambda_n-\Lambda_n)\Rightarrow V(\xi_q)$ on $K$. The uniform hazard error is $O_P(r_n^{-1})$, so exponentiation has a uniformly negligible quadratic remainder at rate $r_n$. Since $F_n^\circ\to F^\circ$ uniformly on $K$, this proves the proposition.
\end{proof}

\section{Main results}
Choose $\tau>h$ and $\kappa/[2(\alpha+\tau)]<\lambda<1$. Put $M_n=r_n^{2\lambda/\kappa}$ and complete the estimator by zero outside $\|q\|\le M_n$, denoting it by $\widetilde p_{n,M}$. The radius is oracle in the three main theorems. A risk-set-based alternative is given below.
\begin{theorem}\label{th:weighted}
Under (R),
\[
 r_n(\widetilde p_{n,M}-p_n)/p_n(\one)\Rightarrow Z
 \quad\text{in }\ell^\infty_\tau(\Q).
\]
For the normalized estimator $\widehat F^\circ=\widetilde p_{n,M}/\widetilde p_n(\one)$,
\[
 r_n(\widehat F^\circ-F_n^\circ)\Rightarrow\mathbb G,
 \qquad \mathbb G(q)=Z(q)-F^\circ(q)Z(\one),
\]
in the same space. The Gaussian limits have finite weighted norm almost surely precisely when $\tau>h$.
\end{theorem}
In particular, the covariance of the normalized limit is
\[
 \operatorname{Cov}(\mathbb G(q),\mathbb G(q'))
 = F^\circ(q)F^\circ(q')\int (\xi_q-\xi_{\one})(\xi_{q'}-\xi_{\one})\,d\nu.
\]
The same marked measure governs all directions; they are not treated as independent scalar processes.
The critical weight admits the alternative expression
\[
 h=\frac{\kappa}{2}(1-2p_*).
\]
Thus the unweighted topology ($\tau=0$) is admissible for $p_*>1/2$, but not for $p_*\le1/2$. A positive weight exceeding $h$ is required in the strong-censoring regime. This identifies the additional radial damping needed beyond the weak-censoring setting of MNS; the claim is a weak convergence result, not a strong approximation at the random order-statistic threshold.

\paragraph{Second-order centering.}
Theorem~\ref{th:weighted} is centered at the exact finite-threshold ratio and requires no second-order hypothesis. To replace that ratio by its homogeneous limit, put $R_t(q)=S_X(t;q)/S_X(t;\one)$. Suppose additionally that there is a positive auxiliary function $A_2\in RV_\rho$, $\rho\le0$, with $A_2(t)\to0$, such that
\begin{equation}\label{eq:secondorder}
 \frac{R_t(q)-F^\circ(q)}{A_2(t)}\longrightarrow D_2(q)
 \quad\text{locally uniformly on }(0,\infty)^d.
\end{equation}
Only the event law is subject to this second-order condition.

\begin{corollary}\label{cor:secondorder}
Under (R), \eqref{eq:secondorder} and $\tau>h$,
\[
 \left\|(F_n^\circ-F^\circ)/A_2(b_n)-D_2\right\|_\tau\to0.
\]
If $r_n A_2(b_n)\to\ell\in[0,\infty)$, every normalized NA or KM estimator obeying Theorems~\ref{th:weighted}, \ref{th:km}, \ref{th:dirtrim} or \ref{th:boundary} satisfies
\[
 r_n(\widehat F^\circ-F^\circ)\Rightarrow\mathbb G+\ell D_2
 \quad\text{in }\ell^\infty_\tau(\Q).
\]
In particular the limit is centered for $\ell=0$.
\end{corollary}
\begin{proof}
The identity $R_t(su)=R_t(s\one)R_{ts}(u)$ gives
$D_2(su)=F^\circ(u)D_2(s\one)+s^{\rho-\alpha}D_2(u)$.
The continuous function $g(s)=s^\alpha D_2(s\one)$ satisfies
$g(sv)=g(s)+s^\rho g(v)$, so $g(s)=c\int_1^s v^{\rho-1}dv$
for some constant $c$ (commute $s,v$ if $\rho\ne0$, and use the continuous additive equation in logarithmic coordinates if $\rho=0$).

For $s=2^mv$, $1\le v<2$, telescope the product of diagonal ratios at $2^jt$, $j=0,\ldots,m$, with multipliers two except the last, $v$. By \eqref{eq:secondorder}, each local ratio differs from its power limit by at most $CA_2(2^jt)$. Its preceding product is at most $C2^{j(-\alpha+\eta)}$ by the diagonal power bound, while the following power product is at most $C s^{-\alpha}2^{j\alpha}$. Regular variation of $A_2$ gives $A_2(st)/A_2(t)\le Cs^\eta$ for any $\eta>0$ and large $t$. Summation therefore yields
$|R_t(s\one)-s^{-\alpha}|\le CA_2(t)s^{-\alpha+2\eta}$. For $q=su\in\Q$ with $s=\|q\|$, the angles $u$ belong to $[A^{-1},1]^d$, so \eqref{eq:secondorder} and the factorization give the same bound for $|R_t(q)-F^\circ(q)|$. Passing to the pointwise limit gives $|D_2(q)|\le Cs^{-\alpha+2\eta}$. Choose $2\eta<\alpha+\tau$; weighted tails then vanish uniformly, and local uniform convergence completes the proof of the weighted expansion. Slutsky's theorem gives the asserted limit.
\end{proof}
For survival Clayton at common scales, let $a=\alpha\theta$, $S(q)=\sum_j q_j^a$. A uniform Taylor expansion on $\Q$ gives $A_2(t)=t^{-a}$ and
\[
 D_2(q)=\frac{d-1}{\theta}F^\circ(q)\left(\frac1{S(q)}-\frac1d\right).
\]
The same expansion holds locally uniformly on the positive orthant since $S(q)$ is bounded away from zero on compacts. Thus the simulation model satisfies \eqref{eq:secondorder}; exact Pareto models have $D_2=0$. Unadjusted multiplier bands for $F^\circ$ are justified when $\ell=0$; for nonzero drift a separate bias correction is needed.

\begin{theorem}\label{th:km}
Under (R) and the admissible $(\tau,\lambda)$ of Theorem~\ref{th:weighted}, the completed Kaplan--Meier estimator has the same limit. If estimated multiplicative thresholds satisfy $r_n\max_j|\widehat u_{j,n}/u_{j,n}-1|=o_P(1)$, and, for all large $n$, $|F_n^\circ(q\odot(\one+e))-F_n^\circ(q)|\le C\|e\|_\infty\|q\|^{-\alpha}$ uniformly for $q\in\Q$ and sufficiently small $\|e\|_\infty$, the same normalized limit, centered at the oracle $F_n^\circ$, holds for estimated thresholds. Here $\odot$ is componentwise multiplication.
\end{theorem}
For multiplier inference define $\widehat H=Y/n$, $d\widehat H_1=dN/n$ and
\[
 \widehat\xi_i(q)=\int_{(0,1]}\frac{1\{W_i(q)\ge v\}}{\widehat H(v;q)^2}d\widehat H_1(v;q)-\frac{\Delta_i(q)1\{W_i(q)\le1\}}{\widehat H(W_i(q);q)}.
\]
Zero numerators give zero contributions. The empirical influences sum to zero exactly, since summing their first terms gives $n\int d\widehat H_1/\widehat H$, as does summing their second terms. With i.i.d. $N(0,1)$ multipliers $e_i$ independent of the data and $\widehat r_n^2=Y(1;\one)$, define inside the completion radius
\[
 \mathbb G_n^*(q)=\frac{\widehat r_n}{n}\widehat F^\circ(q)\sum_i e_i[\widehat\xi_i(q)-\widehat\xi_i(\one)].
\]
\begin{theorem}\label{th:boot}
Under (R), with oracle thresholds, the completed multiplier process converges conditionally in probability to $\mathbb G$ in the weighted space. If the distribution of $\|\mathbb G\|_\tau$ is continuous and strictly increasing at its target quantile, multiplier quantiles yield asymptotic simultaneous confidence bands for $F_n^\circ$. If also $r_n\|F_n^\circ-F^\circ\|_\tau\to0$, the bands cover the limiting function $F^\circ$ asymptotically. No estimated-threshold multiplier theorem is asserted.
\end{theorem}
For a fixed direction $\theta\in\Q$ and a measurable kernel $w$ satisfying $\int_1^\infty |w(t)|t^\tau dt<\infty$, integration of $f(t\theta)$ is a bounded linear map on the measurable weighted process space, with norm at most $\|\theta\|^\tau\int_1^\infty |w(t)|t^\tau dt$. This gives the corresponding directional functional limit.
\paragraph{Remark (connection with the univariate MNS process).}
The diagonal $t\one$ has the scalar random-censoring structure for the two latent minimum radii (not the individual margins when $d>1$). The same arguments apply in dimension one under univariate regular variation. In the notation of MNS \cite{mns}, write $\alpha=1/\gamma_1$, $\beta=1/\gamma_2$, $\gamma=1/\kappa$ and $p=p_*=\gamma/\gamma_1$. Our boundary becomes
\[
 \tau>h=\frac{1}{2}\left(\frac{1}{\gamma_2}-\frac{1}{\gamma_1}\right)
 =\frac{1-2p}{2\gamma}.
\]
The consistent scalar Hill and concomitant estimators of $\gamma$ and $p$ yield the plug-in weight $(1-2\widehat p)/(2\widehat\gamma)+\varepsilon$ for a fixed $\varepsilon>0$. This is not an estimated-order-statistic-threshold limit.

For completeness, the diagonal normalized Gaussian limit has the representation (see Section 6.2)
\[
 \mathbb G(t\one)\overset{d}=\sqrt p\,t^{-\alpha}
 \{B(t^\kappa)-B(1)\},\qquad t\ge1,
\]
with $B$ standard Brownian motion and equality in law as processes. The integral with kernel $t^{-1}$, corresponding to the unweighted tail-index functional of MNS, is continuous in our weighted topology only if one can choose $h<\tau<0$, which is equivalent to $p>1/2$. Thus our full-range process convergence does not imply a full-range Gaussian limit for the original MNS estimator.

The Box--Cox kernel $t^{-1-b}$ of Beirlant, Worms and Worms \cite{bww} defines a bounded integral functional when $h<\tau<b$; their condition $p+b\gamma>1/2$ is exactly $b>h$. Under negligible weighted bias, the continuous mapping theorem and the delta method for $I_b=1/(\alpha+b)\mapsto I_b/(1-bI_b)$ give variance
\[
 \frac{p\kappa(\alpha+b)^2}{\alpha^4\{2(\alpha+b)-\kappa\}},
\]
by integrating the diagonal Brownian covariance. For $b=0$ and $p>1/2$ this is $p\gamma_1^2/(2p-1)$, the MNS variance. This known damping mechanism is not our proposed estimator.

\subsection{Observable weight and radius calibration}
The sharp boundary suggests a data-driven weight and a count-based completion with oracle marginal thresholds.
Fix $t_0>1$ and a safety margin $\varepsilon>0$. Define $K_n(t)=Y(1;t\one)=\sum_i1\{W_i(\one)\ge t\}$, $K_n=K_n(1)$, and
\[
 \widehat\kappa=-\frac{\log\{K_n(t_0)/K_n\}}{\log t_0},
 \qquad
 \widehat p=\frac{\sum_i\Delta_i(\one)1\{W_i(\one)>1\}}{K_n}.
\]
These quantities are well defined with probability tending to one: for fixed $t>0$, the rare-event count variance bound yields $K_n(t)/r_n^2\to_P t^{-\kappa}$. Moreover, independence of the two latent radii gives
\[
 \frac{P(W(\one)>1,\Delta(\one)=1)}{a_n}
 =\int_{(1,\infty)}G_n^\circ(t\one)\{-dF_n^\circ(t\one)\}
 \longrightarrow\frac{\alpha}{\kappa}.
\]
Indeed, on bounded intervals this follows from local uniform convergence of the continuous survival functions and Stieltjes integration; the tail above $T$ is bounded by $F_n^\circ(T\one)G_n^\circ(T\one)$, whose limit is $T^{-\kappa}$. The same count variance bound then implies $\widehat p\to_P p_*$. In particular $\widehat\kappa\to_P\kappa$ and $\widehat h=\widehat\kappa(1-2\widehat p)/2\to_P h$.

Set
\[
 \widehat\tau=\widehat h+\varepsilon,\qquad
 \widehat\lambda=\tfrac12\left(1+
 \frac{\widehat\kappa}{\widehat\kappa+2\varepsilon}\right),
 \qquad m_n=\lceil K_n^{1-\widehat\lambda}\rceil.
\]
Use the $m_n$-th largest observed $W_i(\one)$ as $\widehat M_n$ (truncated below at one), and complete the NA or KM estimator and multiplier process at $\widehat M_n$. On exceptional samples with unavailable count ratios, one may use a fixed finite grid instead; their probability tends to zero under the hypotheses.

Here $\widehat\tau\to_P\tau_0=h+\varepsilon$ and $\widehat\lambda\to_P\lambda_0=(1+\kappa/(\kappa+2\varepsilon))/2$. Choose fixed $\tau_-\in(h,\tau_0)$ and sufficiently close exponents $\lambda_-<\lambda_0<\lambda_+$ in $(\kappa/[2(\alpha+\tau_-)],1)$. The bracketing argument below applies to the random count $m_n=r_n^{2(1-\lambda_0+o_P(1))}$ without independence from the radius. It proves equivalence in the fixed $\tau_-$ topology. For the centered process and the conditional multiplier process alike, the difference of the norms with $\widehat\tau$ and $\tau_0$ is negligible: the weights converge uniformly on each fixed compact and the outer tails of both norms are bounded by that in the $\tau_-$ topology. The same argument uses conditional probability in probability for the multipliers. Thus calibration gives asymptotic simultaneous coverage for $F_n^\circ$ under Theorem~\ref{th:boot}'s quantile condition at $\tau_0$; for $F^\circ$ require the bias condition in the stronger $\tau_-$ norm. This does not establish estimated-threshold bootstrap validity.

\subsection{Directional trimming and its random boundary}\label{sec:directionaltrim}
The radial completion can be replaced by a direction-dependent observable domain. Let $\Theta_A=\{\theta:\|\theta\|_\infty=1,\ \min_j\theta_j\ge A^{-1}\}$ and $t_0(\theta)=1/\min_j\theta_j$. Set $m_n=\lceil r_n^{2(1-\lambda)}\rceil$ and define
\[
 \widehat R_n(\theta)=\sup\{t\ge t_0(\theta):Y(1;t\theta)\ge m_n\},\qquad
 \widehat{\mathcal Q}_{A,n}=\{q\in\Q:Y(1;q)\ge m_n\}.
\]
An empty radial section is understood to contribute no points. Write $\widetilde p_n^{\rm tr}=\widetilde p_n1_{\widehat{\mathcal Q}_{A,n}}$. Unlike a common radial cutoff, this construction uses the available information separately in each direction.
\begin{theorem}[Directional completion]\label{th:dirtrim}
Under (R), directional completion has the same weighted NA and KM limits as in Theorems 1--2 and the same conditional multiplier limit as in Theorem 3. The count may be replaced by the observable $\lceil K_n^{1-\lambda}\rceil$, since $K_n/r_n^2\to_P1$.
\end{theorem}
\begin{proof}
Choose $\lambda_-<\lambda<\lambda_+$ within the admissible interval and put $M_\pm=r_n^{2\lambda_\pm/\kappa}$. With sufficiently small $\omega$ in \eqref{eq:potter}, $\lambda_-(1+2\omega/\kappa)<\lambda<\lambda_+(1-2\omega/\kappa)$. The expected diagonal count at $M_-$ divided by $m_n$ tends to infinity, and that at $M_+$ divided by $m_n$ tends to zero. By \eqref{eq:angular} the same holds uniformly for directions $\theta\in\Theta_A$, and the risk envelopes have probability of order the corresponding diagonal risk. The localized VC bound gives relative deviations $O_P((nP(W(M_\pm\one)\ge1))^{-1/2})=o_P(1)$ uniformly in $\theta$, where the counts diverge by $\lambda_+<1$ and small $\omega$. Monotonicity gives, with probability tending to one,
\[
 \Q\cap\{\|q\|\le M_-\}\subseteq\widehat{\mathcal Q}_{A,n}
 \subseteq\Q\cap\{\|q\|\le M_+\}.
\]
This argument also works for a random count $m_n=r_n^{2(1-\lambda+o_P(1))}$, since both expected-count ratios have strict polynomial separation. Compare completion at the random domain and at $M_+$: their difference is supported beyond $M_-$. The centered weighted process has negligible tails there by the block bounds of Section 6.1, while the scaled deterministic part is at most $Cr_n M_-^{-\alpha-\tau+\omega}=o(1)$ by admissibility of $\lambda_-$ and small $\omega$. The same comparison applies to KM and, using conditional tail bounds, to the multiplier process. Since $Y(1;\one)/r_n^2\to_P1$ and $m_n/r_n^2\to_P0$, the reference point is retained with probability tending to one, so all completions use the same reference denominator.
\end{proof}

\subsection{A common norm-based trimming radius}
For a simpler observable completion, use the diagonal risk count $K_n(t)=Y(1;t\one)$ and the deterministic intermediate count $m_n$ of the preceding subsection. Let $\widehat M_n$ be the $m_n$-th largest $W_i(\one)$, and retain the domain
\[
 \widehat{\mathcal D}_n=\{q\in\Q:\|q\|_\infty\le\widehat M_n\}.
\]
This is a norm-based restriction on the index set, not a transformation of the censored observations into their norms. Indeed, for every retained $q$, componentwise monotonicity gives $Y(1;q)\ge K_n(\widehat M_n)\ge m_n$. Thus the common radius guarantees a minimum risk count simultaneously over the entire retained cone. It is conservative relative to directional completion, but avoids estimating an angular boundary.

\begin{theorem}[Common radial completion and boundary]\label{th:boundary}
Under (R), common norm-based completion has the same weighted NA, KM and conditional multiplier limits, also with $\lceil K_n^{1-\lambda}\rceil$. For the deterministic count $m_n$ in either exact Pareto model of Section~\ref{sec:examples}, put $s_n=(r_n^2/m_n)^{1/\kappa}$. Then
\[
 \sqrt{m_n}(\widehat M_n/s_n-1)\Rightarrow N(0,\kappa^{-2}).
\]
\end{theorem}
\begin{proof}
Apply the same bracketing proof at the diagonal count to obtain $M_-\le\widehat M_n\le M_+$ with probability tending to one. The random and deterministic completions differ only beyond $M_-$; the proof of Theorem~\ref{th:dirtrim} applies verbatim to that shell. No independence of the common radius and the process, or linearization at a random endpoint, is needed.

In the exact Pareto model, for fixed $x\in\mathbb R$ and sufficiently large $n$, the count at $t_n=s_n(1+x/\sqrt{m_n})$ is binomial with mean
\[
 nP(W(\one)>t_n)=m_n(1+x/\sqrt{m_n})^{-\kappa}
 =m_n-\kappa x\sqrt{m_n}+O(1).
\]
Its variance is asymptotic to $m_n$, since $m_n\to\infty$ and $m_n/n\to0$. By continuity of the diagonal radii, $P(\widehat M_n\le t_n)=P(K_n(t_n)<m_n)$, where strict and non-strict exceedance counts agree almost surely at the deterministic $t_n$. The binomial central limit theorem gives the limit $\Phi(\kappa x)$, proving the assertion.
\end{proof}
The boundary limit concerns the scalar radius alone. For general slowly varying tails the displayed pure-power centering need not be accurate; no such radius CLT is asserted under (R) alone. The process itself remains indexed by the full multivariate cone. The numerical experiments below concern finite grids and do not test the growing-domain boundary limit.

\section{Simulation design}
We generate independent event and censoring vectors with survival Clayton models
\[
 \overline F(x,y)=(x^{\alpha\theta_X}+y^{\alpha\theta_X}-1)^{-1/\theta_X},\qquad x,y\ge1,
\]
with an analogous censoring survival using $\beta,\theta_C$. Set $\alpha=2$, $\beta\in\{0.5,2,6\}$ and $(\theta_X,\theta_C)\in\{(1,1),(2,0.5)\}$. We use 200 replications per configuration, sample sizes 1000 and 5000, and expected joint counts 50, 100 and 200. The oracle threshold solves $np_n(\one)c_n(\one)=k$. Independent gamma frailties generate the two survival Clayton vectors. Each sample is reused across thresholds. Errors are evaluated against the exact finite-threshold normalized survival at $(1,2),(2,1),(2,2),(3,3)$ and pooled over points and replications. The seed is 20261219.
\begin{table}[htbp]\centering
\begin{tabular}{ccrrr}\toprule
$p_*$ & $(\theta_X,\theta_C)$ & NA & KM & Naive\\\midrule
0.80 & 1, 1 & 0.03594 & 0.03611 & 0.08604 \\
0.80 & 2, 0.5 & 0.03717 & 0.03713 & 0.08755 \\
0.50 & 1, 1 & 0.05140 & 0.05242 & 0.18939 \\
0.50 & 2, 0.5 & 0.05307 & 0.05498 & 0.19311 \\
0.25 & 1, 1 & 0.13380 & 0.13719 & 0.24478 \\
0.25 & 2, 0.5 & 0.14927 & 0.15247 & 0.24778 \\
\bottomrule\end{tabular}
\caption{Pooled RMSE for $n=5000$ and expected joint count 200, based on 200 replications per configuration.}\label{tab:sim}
\end{table}
Table~\ref{tab:sim} shows that both censoring-adjusted estimators outperform the naive estimator in these configurations. Their RMSEs are nearly identical under weak censoring, while errors increase substantially under strong censoring. NA has slightly smaller RMSE in five of the six configurations, but this does not establish general superiority. In particular, the strong-censoring NA biases are positive (approximately 0.067 and 0.074). The full results and simulation script accompany the manuscript. These experiments concern oracle pointwise estimation, not weighted process convergence or simultaneous coverage. We report finite-grid coverage and an independent-component censoring scenario next.

\subsection{Weight calibration on a small grid}
For $n=5000$, $k=200$, $\theta_X=\theta_C=1$ and 200 replicates per regime, use 500 Gaussian draws from the empirical influence covariance and the six-point grid $(1,1)$, $(1,1.25)$, $(1.25,1)$, $(1.25,1.25)$, $(1.5,1.5)$, $(2,2)$. Relative to $\tau=0$, the admissible weight $h+0.25$ changes the 95\% coverage from 97.5 to 97.0\%, 92.0 to 91.5\%, and 81.0 to 93.5\% in the weak, critical and strong regimes. In the latter case mean width increases from 0.3322 to 0.3572 and the mean minimum risk count is only 0.495.

With independent Pareto censoring coordinates (each of exponent $\beta/2$), the radial exponent remains $\beta$. Repeating the same design (seed 20261221), the strong-censoring coverages for $\tau=0$, $\tau=h+0.25$ and $\widehat\tau=\widehat h+0.25$ ($t_0=1.5$) are 76, 93 and 93.5\%, respectively. Yet the estimated weight is admissible in just 53\% of strong-censoring replicates. Full coverage, width, RMSE and tuning tables for both experiments are supplied in the reproducibility package. These finite grids are stress tests, not evidence of uniform validity on growing cones.

\subsection{Paired comparison of trimming domains}\label{sec:trim-sim}
To isolate trimming rather than re-test weighting, use the same sample, normalized NA estimates, $\tau=h+0.25$, and 500 Gaussian multiplier draws for all three domains: untrimmed ($Q$), common radial ($R$), and directional ($D$). Here $Q=\Q\cap\{1,1.25,\ldots,3\}^2$ with $A=2$ has 69 points; $R,D$ are its intersections with the respective random retained domains of Sections 3.2--3.3. For each regime take 200 new replicates with $n=5000$, $k=200$, $\theta_X=\theta_C=1$ (seed 20261222). Use $m_n=\max\{15,\lceil K_n^{1-\lambda}\rceil\}$ with $\lambda=(1+\kappa/(\kappa+0.5))/2$. The fixed floor is a finite-sample safeguard, asymptotically immaterial, and equals 15 in these runs. All targets are $F_n^\circ$.

\begin{table}[htbp]\centering
\small
\setlength{\tabcolsep}{4pt}
\begin{tabular}{rlrrrrrrr}\toprule
$p_*$ & Domain & $|S|$ & $Y_{\min}$ & CP$_S$ & CP$_R$ & $W_R$ & CP$_Q$ & RMSE$_Q^\tau$\\\midrule
0.80 & None &69.0&9.68&.950&.970&.222&.950&.048\\
 & Radial &43.7&17.35&.960&.960&.214&.045&.161\\
 & Directional &57.6&15.13&.955&.970&.221&.045&.099\\
0.50 & None &69.0&1.73&.945&.985&.269&.945&.038\\
 & Radial &14.3&21.14&.940&.940&.241&.000&.151\\
 & Directional &22.7&15.38&.950&.970&.255&.000&.118\\
0.25 & None &69.0&0.05&.930&.975&.258&.930&.021\\
 & Radial &4.0&28.12&.945&.945&.230&.000&.065\\
 & Directional &5.6&17.77&.935&.955&.238&.000&.057\\
\bottomrule\end{tabular}
\caption{Paired trimming comparison (200 replicates). $|S|$ and $Y_{\min}$: mean retained grid size and minimum risk, with $S=Q,R,D$ according to the method. CP$_S$, CP$_R$, CP$_Q$: simultaneous coverage on the retained, common radial and entire grids, respectively. $W_R$: mean untruncated width on the common radial grid. RMSE$_Q^\tau$: mean replicate weighted RMSE of the zero-completed estimator over the entire grid. Width and RMSE exclude the reference point.}\label{tab:trimming}
\end{table}

Each critical value is calibrated on the corresponding $S$, and CP$_Q$ uses the completed estimator and its band also outside $S$. Table~\ref{tab:trimming} isolates a trade-off: directional trimming retains about 32, 59 and 39\% more grid points than common radial trimming, with at least 15 risks at each retained point and similar retained-domain coverage (Monte Carlo standard errors are about 1.5--1.8 percentage points). The estimators coincide on $R$; CP$_R$ and $W_R$ compare bands at identical points. The directional procedure reports bands at more grid points than the radial procedure, not necessarily more precise bands. The completed directional estimator has smaller full-grid weighted RMSE than the radial one, but both have larger RMSE and poor full-grid coverage relative to no trimming: the omitted deterministic tail is not negligible at this finite count. Under strong censoring, untrimmed mean width over $Q$ is 1.122, vs 0.274 and 0.230 over $D$ and $R$, respectively (different domains). Practical reporting should therefore be restricted to the supported domain, not interpret zero completion as a reliable estimate outside it. This fixed-grid experiment illustrates the domain gain but does not verify growing-cone convergence.

\section{Application to Hurricane Ian insurance claims}
\subsection{Source, reconstruction and censoring patterns}
Previous studies of Hurricane Ian National Flood Insurance Program (NFIP) claims include FEMA's descriptive analysis of building and contents payments \cite{fema2023} and the flood-loss model validation of Paramygin and Sheng \cite{paramygin2025}. Our focus, as in Bladt \cite{bladt}, is instead on the joint tail of capped indemnities. We use a reconstructed cohort of these claims from the FEMA archive \texttt{NFIP Redacted Claims.zip}, DataLumos (\href{https://www.icpsr.umich.edu/sites/datalumos/home}{ICPSR}), V2 (8 February 2025) \cite{nfip}. The exact archive version is available at \url{https://www.datalumos.org/datalumos/project/218442/version/V2/view} (file DOI: \href{https://doi.org/10.3886/E218442V2-181882}{10.3886/E218442V2-181882}). We applied the selection logic in Bladt's accompanying \texttt{application.R} to the archived CSV, rather than requesting the current API snapshot. We verified the extraction against the previously processed cohort: all six columns match exactly, in the original row order. The reproducible Python extraction script, counts at each stage and archive checksum accompany the manuscript.

\begin{table}[htbp]
\centering
\begin{tabular}{lr}\toprule
Selection stage & Remaining records\\\midrule
Archived redacted claims & 2,705,056\\
Hurricane Ian event & 48,744\\
Lee County, Florida (FIPS 12071) & 28,569\\
Policy and occupancy restrictions & 3,821\\
Positive building and contents coverage and payments & 1,995\\
Payments no more than respective limits plus one dollar & 1,969\\
Recognized deductible codes & 1,969\\\bottomrule
\end{tabular}
\caption{Reconstruction of the archived Hurricane Ian cohort.}
\label{tab:cohort}
\end{table}

Table~\ref{tab:cohort} gives the selection flow. The policy and occupancy restrictions are occupancy code 11, primary residence, non-condominium coverage code N, policy count one and replacement cost basis R. The one-dollar consistency screen removes 26 observations; payments within one dollar of their coverage limit are snapped to that limit and assigned event mark zero. The admissible deductible codes are 0--5, 9 and A--H. Only the six columns $(Z_1,Z_2,C_1,C_2,\delta_1,\delta_2)$ are exported, where $Z_j$ is the recorded net indemnity after the cap adjustment, and $C_j$ is its respective policy limit.

\begin{table}[htbp]
\centering
\begin{tabular}{lrr}\toprule
Observation pattern $(\delta_1,\delta_2)$ & Count & Percentage\\\midrule
Both censored $(0,0)$ & 102 & 5.18\\
Building only censored $(0,1)$ & 68 & 3.45\\
Contents only censored $(1,0)$ & 391 & 19.86\\
Neither censored $(1,1)$ & 1408 & 71.51\\\midrule
Total & 1969 & 100.00\\\bottomrule
\end{tabular}
\caption{Observed censoring patterns; event mark 1 denotes an uncensored indemnity.}
\label{tab:patterns}
\end{table}

The marginal censoring proportions are $170/1969=8.63\%$ for building and $493/1969=25.04\%$ for contents. In this application the latent claim is defined as the net indemnity that would have been paid without the policy limit, not the original property damage. The archived cohort is not an exact replication of Bladt's later API cohort. The analysis is exploratory: coverage limits are bounded, observations are tied, and independence of event and censoring vectors cannot be established from these data. Restricting to claims with positive payments in both components additionally changes the target population; the estimates refer only to the selected cohort. Thus the asymptotic assumptions of the main theorems are not asserted to hold here.

\subsection{Directional analysis}
\begin{figure}[!htbp]\centering\includegraphics[width=.64\linewidth]{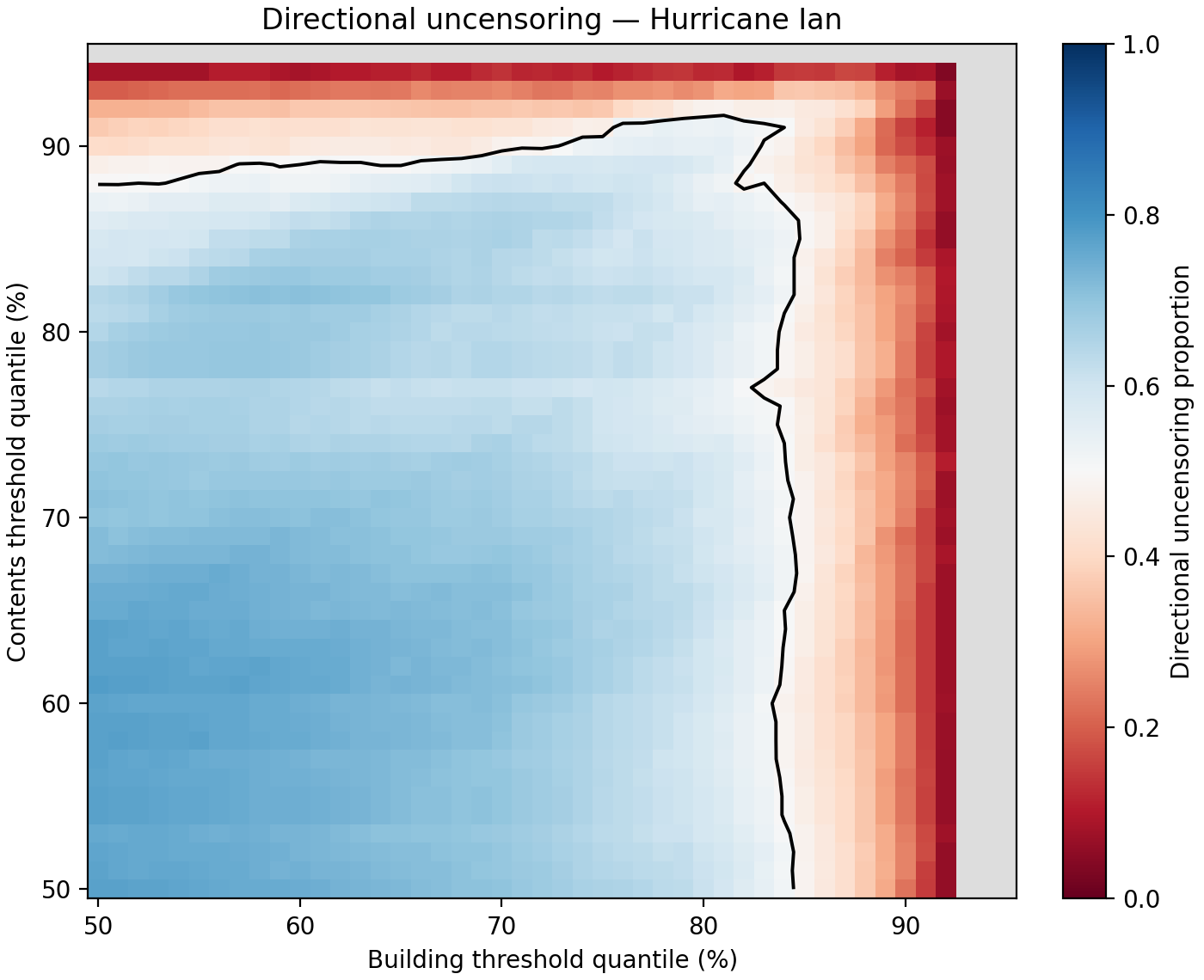}\caption{Empirical directional uncensoring proportions over marginal threshold levels.}\label{fig:map}\end{figure}
Figure~\ref{fig:map} illustrates the heterogeneity of directional censoring. At the empirical marginal 70th percentiles ($154{,}479$ and $39{,}428$ US dollars, rounded), there are 367 joint exceedances and the directional uncensoring fraction is 0.678. At the corresponding 90th percentiles, there are 81 joint exceedances and the fraction is 0.173. This is a finite-sample diagnostic, not an asymptotic phase transition.
\begin{figure}[!htbp]\centering\includegraphics[width=\linewidth]{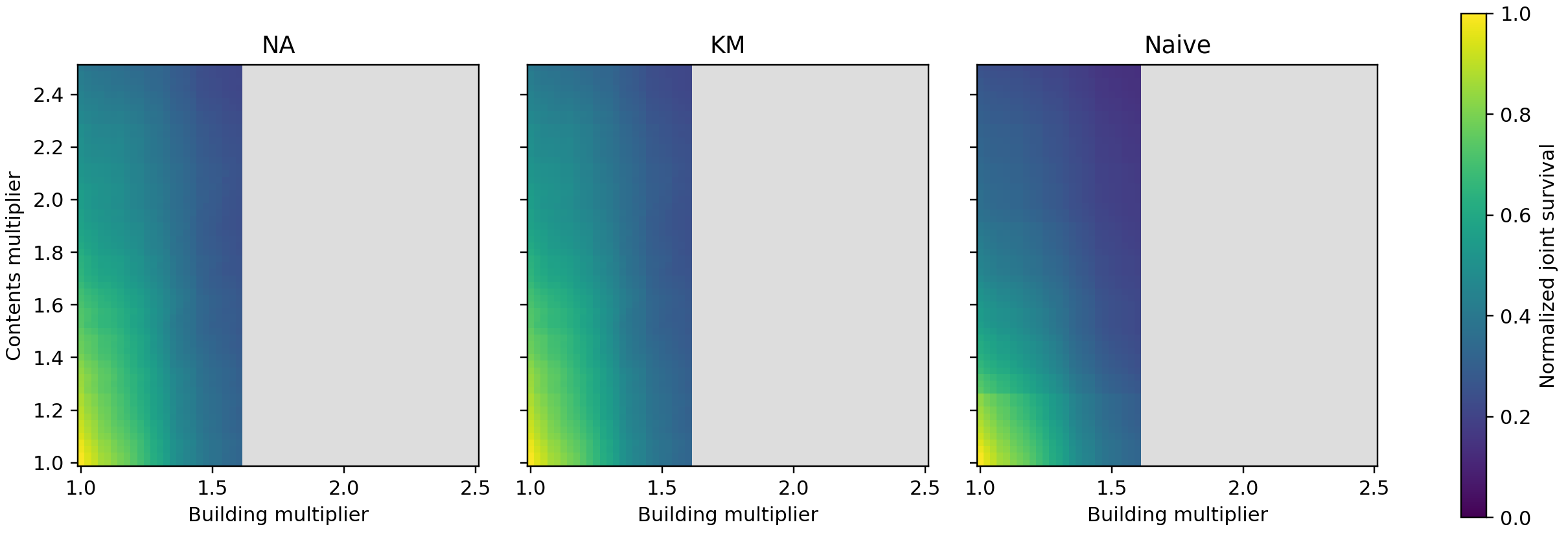}\caption{Normalized joint survival surfaces.}\label{fig:surfaces}\end{figure}
Figure~\ref{fig:surfaces} compares NA, KM and the naive empirical survival. At the diagonal multiplier 1.5, the reported estimates are 0.3103, 0.3093 and 0.2480, respectively. This illustrates the effect of censoring adjustment, not a direct measurement of bias.
\begin{figure}[!htbp]\centering\includegraphics[width=\linewidth]{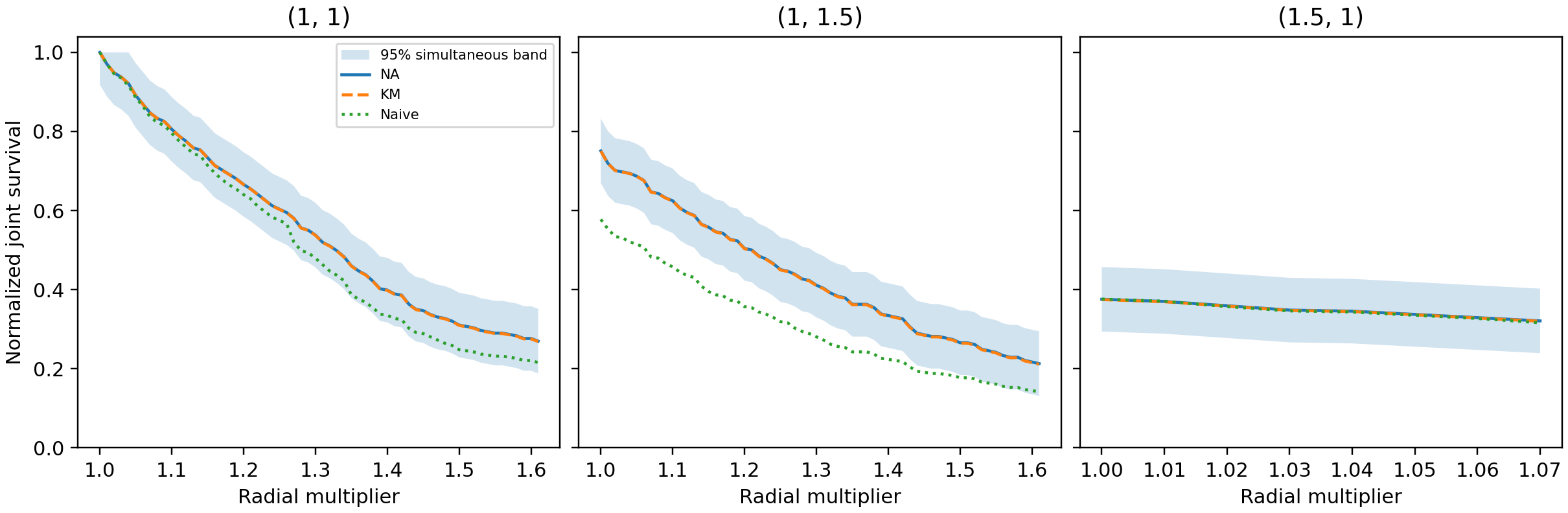}\caption{Directional survival curves and exploratory simultaneous multiplier bands on a finite grid.}\label{fig:bands}\end{figure}
Figure~\ref{fig:bands} illustrates directional uncertainty using 500 multipliers, the unweighted finite-grid maximum ($\tau=0$), and fixed observed thresholds. The untruncated simultaneous half-width is 0.0816 on the retained grid. These descriptive bands use an exploratory minimum count of 50, without the guarantee of Theorem 3. The sensitivity script covers reference quantiles from 60\% to 90\%. For these tied data the reported counts use strict exceedances (conservative relative to $Y$). At the 85th-percentile reference threshold no record survives the diagonal multiplier 1.25, so a radial exponent based on this multiplier cannot even be computed there.
\FloatBarrier
\section{Proofs}
\subsection{Localized radial control}
We give the radial argument in detail because compact weak convergence alone does not control the weighted norm. Throughout, constants may depend on the fixed angular aperture but not on the radial block or sample size.

\paragraph{Step 1: Probability bands.}
Write $s=2^m$, $K_m=\{q\in\Q:s\le\|q\|\le2s\}$, $b=P(W(s\one)\ge1)$ and $r_s=\sqrt{nb}$. Write $P_n$ for the empirical measure of the standardized observations and $P=P_n^{\rm law}$ for its population law (depending on $n$). Let $K_*$ be a fixed compact angular rectangle containing all $q/s$ for $s\le\|q\|_\infty\le2s$ in the enlarged cone. Set $H(v;u)=P(W(su)\ge v)$ and let $H_1$ be its marked failure subdistribution. Partition $(0,1]$ into consecutive half-open intervals $J_j=(l_j,u_j]$ at the levels $2^jb$ of the continuous diagonal risk, stopping at probability one. Flat portions may be assigned to either adjacent band using a consistent partition. The same risk bounds hold at the endpoints by continuity. By \eqref{eq:angular}, uniformly in $u\in K_*$,
\[
 H(v;u)\asymp 2^jb,\qquad H_1(J_j;u)\le C2^jb,\qquad v\in J_j.
\]
The common envelope can be taken as $E_j=\{z_k\ge sl_j\inf_{u\in K_*}u_k,\ \forall k\}$, with $P(E_j)\le C2^jb$ by the diagonal sandwich (if $l_j=0$, the terminal band has $2^jb\ge1/2$). The risk and anchored failure classes are VC: the latter is a finite union over coordinates having mark one and satisfying all minimizing linear comparisons and the radial interval restriction. Ties are included by non-strict minimizing inequalities. We use the VC entropy and maximal inequalities of \cite{vdvw}.

\paragraph{Step 2: Local empirical bounds.}
For a VC class of indicators supported on $E_j$, condition on the number $L_j$ of observations in $E_j$. The conditional VC maximal inequality, followed by the binomial fluctuation bound, yields
\[
 E\sup_{f}|(P_n-P)f|
 \le \frac{C E\sqrt{L_j}+E|L_j-nP(E_j)|}{n}
 \le C\sqrt{2^jb/n}.
\]
Denote the suprema for the risk and anchored failure increments by $D_{0j}$ and $D_{1j}$, respectively. Thus $E(D_{0j}+D_{1j})\le C\sqrt{2^jb/n}$. In particular,
\[
 E\sup_{u,v}\left|\frac{\widehat H(v;u)}{H(v;u)}-1\right|
 \le \sum_j\frac{CE D_{0j}}{2^jb}\le C/r_s.
\]
Let $A_s$ be the event that this relative error is at most one half. Then $P(A_s^c)\le C/r_s$.

\paragraph{Step 3: Nonlinear hazard control.}
The exact decomposition is
\[
 \widehat\Lambda-\Lambda=\int\frac{d(\widehat H_1-H_1)}{H}
 +\int(\widehat H^{-1}-H^{-1})d\widehat H_1.
\]
On $J_j$, integration by parts bounds the first integral by $CD_{1j}/(2^jb)$, since the reciprocal risk is monotone and its total variation on the band is at most $C/(2^jb)$. On $A_s$, the empirical failure mass on the band is bounded by the empirical risk at its lower endpoint, hence by $C2^jb$. The second integral is therefore bounded by $CD_{0j}/(2^jb)$. For clarity, if $A(v)$ is a signed cumulative increment anchored at $l_j$ and $g$ is a bounded monotone integrand, summation by parts bounds $|\int_{(l_j,u_j]}g\,dA|$ by $(\sup|g|+\operatorname{TV}(g))\sup|A|$, including the left-continuous risk convention. Summation gives
\[
 E\left[1_{A_s}\sup_{u\in K_*}|\widehat\Lambda(su)-\Lambda(su)|\right]
 \le \frac{C}{r_s}\sum_{j\ge0}2^{-j/2}\le C/r_s.
\]
Intersect $A_s$ with the event that the hazard error is at most one, calling the result $B_s$. Markov's inequality gives $P(B_s^c)\le C/r_s$. The inequality $|e^{-x}-1|\le e|x|$ for $|x|\le1$ transfers the preceding bound to the relative survival error.

\paragraph{Step 4: Summation over radial blocks.}
Choose $\omega>0$ (an exponent slack, not a confidence level) so small that $3\omega<\tau-h$, $\lambda(1+2\omega/\kappa)<1$ and $2\lambda(\alpha+\tau-\omega)>\kappa$. All are possible by the strict admissibility inequalities. We reuse $\omega$ in subsequent estimates, decreasing it when necessary. From \eqref{eq:potter}, $r_s\ge c r_n s^{-\kappa/2-\omega}$, so the probability of any bad block up to $M_n$ is bounded by
\[
 \sum_{2^m\le M_n}C/r_{2^m}\le Cr_n^{-1}M_n^{\kappa/2+\omega}=o(1).
\]
The same estimates show uniform relative consistency there, by Markov's inequality for each fixed positive hazard-error tolerance and summation over blocks. For $T_n=r_n(\widetilde p_n-p_n)/p_n(\one)$ the expected weighted supremum on a good block is bounded by
\[
 Cs^{-\tau}r_ns^{-\alpha+\omega}/r_s\le Cs^{h-\tau+2\omega}.
\]
Thus for each $\eta>0$,
\[
 \limsup_n P^*\left(\sup_{2^J\le\|q\|\le M_n}\|q\|^{-\tau}|T_n(q)|>\eta\right)
 \le \frac C\eta\sum_{m\ge J}2^{-m(\tau-h-2\omega)}.
\]
This tends to zero as $J\to\infty$. No uniform linearization on the expanding cone is needed.
\subsection{Completion and sharpness}
Outside the completion radius the deterministic error is bounded by
\[
 Cr_nM_n^{-\alpha-\tau+\omega}=Cr_n^{1-2\lambda(\alpha+\tau-\omega)/\kappa}=o(1).
\]
For $\tau>h$ we have $\alpha+\tau>\kappa/2$, so the positive admissible interval for $\lambda$ is nonempty. Proposition~\ref{prop:compact} and the preceding tail control yield weighted convergence by the converging-together argument (with outer probability where necessary). For normalization use the exact identity
\[
 r_n(\widehat F^\circ(q)-F_n^\circ(q))=
 \frac{T_{n,M}(q)-F_n^\circ(q)T_{n,M}(\one)}{1+T_{n,M}(\one)/r_n}.
\]
The bound \eqref{eq:potter} and compact convergence imply $\|F_n^\circ-F^\circ\|_\tau\to0$, since $\alpha+\tau-\omega>0$. This proves the normalized assertion.

For sharpness, take locally continuous versions on an increasing compact exhaustion of the cone. The identity $\xi_{tq}(tz,\delta)=t^\kappa\xi_q(z,\delta)$ and homogeneity of $\nu$ give $Z(t\cdot)\overset{d}=t^h Z(\cdot)$ on positive compact index sets. Compact Gaussian continuity and Fernique's theorem imply $E\sup_{q\in K_m}|Z(q)|\le C2^{mh}$. The weighted block suprema are therefore summable in expectation for $\tau>h$.

Conversely, on the diagonal let $R=W(\one)$ and $D=\Delta(\one)$. The diagonal marked measure has radial density $\kappa r^{-\kappa-1}dr$ and event submeasure $\alpha r^{-\kappa-1}dr$ by the independent latent radial tails. Thus its conditional event-mark probability is $p_*$ at each finite radial value. Homogeneity gives
\[
 Z(t\one)=V\!\left[t^{-\alpha}
 \{p_*(R\wedge t)^\kappa-D R^\kappa1\{R\le t\}\}\right].
\]
For $1\le s\le t$, direct integration over $R\le s$, $s<R\le t$ and $R>t$ yields the covariance $p_*s^\beta t^{-\alpha}$: the middle interval contributes zero after averaging over $D$, while the first and last contribute $p_*(1-p_*)s^\kappa$ and $p_*^2s^\kappa$ before multiplication by $(st)^{-\alpha}$. The continuous diagonal process thus has the law of $\sqrt{p_*}t^{-\alpha}B(t^\kappa)$ for standard Brownian motion $B$. The law of the iterated logarithm gives
\[
 \limsup_{t\to\infty}\frac{|Z(t\one)|}{t^h\sqrt{2\log\log(t^\kappa)}}=\sqrt{p_*}\quad\text{a.s.}
\]
Hence the weighted supremum is infinite almost surely for $\tau\le h$. The normalization term is of order $t^{-\alpha}$ and is negligible relative to the iterated-logarithm scale. This establishes sharpness for both Gaussian limits.
\subsection{Product-limit and threshold transfer}
\paragraph{Step 1: Uniform control of the product remainder.}
For each coordinate, the observed values of distinct individuals are almost surely distinct. On this event, at most $d$ individuals can share any directional radius, simultaneously for all $q$. Write $D_v=\Delta N(v;q)$ and $Y_v=Y(v;q)$. On the good block events of the preceding proof, $Y(1;q)\ge c r_n^2\|q\|_\infty^{-\kappa-2\omega}$, which diverges uniformly up to $M_n$. In particular $D_v/Y_v\le1/2$ for large $n$. The elementary inequality $0\le-\log(1-x)-x\le x^2$ for $0\le x\le1/2$ gives
\[
 0\le \log(\widetilde p_n(q)/\widetilde p_n^{KM}(q))
 \le \sum_{v\le1}D_v^2/Y_v^2
 \le d\sum_{k\ge Y(1;q)} k^{-2}
 \le C_d/Y(1;q).
\]
The penultimate inequality uses the strictly decreasing integer risk counts at distinct observed radii. Relative consistency on the good blocks and $1-e^{-x}\le x$ now imply
\[
 \frac{r_n|\widetilde p_n(q)-\widetilde p_n^{KM}(q)|}{p_n(\one)}
 \le C r_n^{-1}\|q\|_\infty^{\beta+3\omega}.
\]
After completion, the difference vanishes outside $M_n$. Its weighted norm is bounded in probability by
\[
 C r_n^{-1}\max(1,M_n^{\beta-\tau+3\omega})=o(1),
\]
since $\beta-\tau+3\omega<\kappa/2$ and $\lambda<1$. The reference-point estimators are relatively consistent, and their scaled difference tends to zero. The exact ratio identity used in Theorem 1 therefore transfers the normalized limit to KM.

\paragraph{Step 2: Multiplicative threshold perturbations.}
Let $e_{j,n}=\widehat u_{j,n}/u_{j,n}-1$, $e_n=\max_j|e_{j,n}|$ and $q'=q\odot(\one+e_{\cdot,n})$. Before completion, the estimated-threshold estimator at $q$ is exactly the oracle estimator at $q'$, including its directional marks. With probability tending to one, $q'$ belongs to the enlarged cone. The proof of Theorem 1 applies there, using Proposition~\ref{prop:compact} and \eqref{eq:potter}--\eqref{eq:angular}. On each fixed compact, continuity of the Gaussian limit gives stochastic equicontinuity under the shift $q\mapsto q'$. Outside that compact, the weighted difference is bounded by the sum of two weighted tails, because $\|q'\|_\infty/\|q\|_\infty$ tends uniformly to one. Taking the compact radius to infinity gives a negligible stochastic shift. The deterministic centering shift satisfies
\[
 r_n\sup_q\|q\|_\infty^{-\tau}|F_n^\circ(q')-F_n^\circ(q)|
 \le C r_n e_n=o_P(1),
\]
by the assumed multiplicative Lipschitz bound and $\alpha+\tau>0$.

\paragraph{Step 3: Completion and normalization.}
The two completion indicators can differ only where $\|q\|_\infty$ is comparable to $M_n$. On this region, uniform relative consistency up to twice the completion radius bounds the scaled weighted survival by $O_P(r_n M_n^{-\alpha-\tau+\omega})=o_P(1)$. The good-block proof remains valid up to twice the radius, since the minimal effective count still diverges. Thus the completion mismatch is negligible. Applying the ratio identity at the perturbed reference point proves the normalized assertion. The same uniform product remainder applies to the perturbed directions, completing the transfer to KM.

\paragraph{A sufficient rate condition for marginal standardization.}
For clarity, the rate assumption in Theorem 2 is not automatic. Suppose marginal threshold estimators satisfy $\sqrt{k_{j,n}}(\widehat u_{j,n}/u_{j,n}-1)=O_P(1)$, where $k_{j,n}=nP(Z_j>u_{j,n})\to\infty$. If $\max_j r_n^2/k_{j,n}\to0$, then $r_ne_n=o_P(1)$ by the fixed dimension and the marginal rates. This sufficient condition may fail when both vectors exhibit strong joint tail dependence. No oracle equivalence is claimed in that case.
\subsection{Multiplier convergence}
\paragraph{Step 1: Conditional localization.}
Write $P_n=n^{-1}\sum_i\delta_{(Z_i,\delta_i)}$ and $L_n^*(f)=n^{-1}\sum_i e_i f_i$. For the risk and anchored failure classes on a probability band $J_j$ of the block $s$, the Gaussian VC entropy bound gives
\[
 E_e\sup_f |L_n^*(f)|\le C\sqrt{P_n(E_j)/n}.
\]
Here $E_e$ denotes conditional expectation over the multipliers. The envelope counts satisfy $P_n(E_j)\le C2^jb$ simultaneously on an event of probability tending to one: indeed the binomial mean absolute deviation and Markov's inequality bound the probability of violation on a band by $C/(r_s2^{j/2})$. Summing first over bands and then over radial blocks gives $O(r_n^{-1}M_n^{\kappa/2+\omega})=o(1)$. Intersect this event with the good risk and survival events of the preceding proof.

On this intersection, the reciprocal empirical risk on a band is bounded by $C/(2^jb)$ and its variation is bounded by the same quantity. The empirical failure mass is at most $C2^jb$. Writing $R_v=1\{W(q)\ge v\}$ and $D_v=\Delta(q)1\{W(q)\le v\}$, we have the exact representation
\[
 L_n^*(\widehat\xi_q)=\int\frac{L_n^*(R_v)}{\widehat H^2}\,d\widehat H_1
 -\int\frac{dL_n^*(D_v)}{\widehat H}.
\]
Integration by parts in the second term uses increments anchored at the lower band endpoint (with the left-risk convention). Both terms on $J_j$ have conditional expected supremum bounded by $C/(r_s2^{j/2})$. Consequently,
\[
 E_e\sup_{u\in K_*}|L_n^*(\widehat\xi_{su})|\le C/r_s.
\]
\paragraph{Step 2: Weighted conditional tail control.}
Since $\widehat r_n/r_n\to_P1$ by the binomial variance bound and $\widehat F^\circ(su)\le Cs^{-\alpha+\omega}$ on the good events, the block bound for the normalized multiplier process is
\[
 E_e\sup_{q\in K_m}\|q\|_\infty^{-\tau}|\mathbb G_n^*(q)|
 \le C\{2^{m(h-\tau+2\omega)}+2^{-m(\alpha+\tau-\omega)}\}.
\]
The second summand accounts for the reference-point influence. Both series are summable. Conditional Markov's inequality thus gives, for each $\eta>0$,
\[
 \lim_{J\to\infty}\limsup_n P\left(P_e\left(
 \sup_{\|q\|_\infty\ge2^J}\|q\|_\infty^{-\tau}|\mathbb G_n^*(q)|>\eta\right)>\eta\right)=0.
\]
Outer probabilities may be used throughout.
\paragraph{Step 3: Compact conditional convergence.}
Fix a compact $K$ and $\epsilon>0$. Consider the union of risk indicators and marked failure increments anchored at $\epsilon$, indexed by $(v,q)\in[\epsilon,1]\times K$. Its envelope has probability $O(a_n)$. The conditional Gaussian process $U_n^*(f)=r_n^{-1}\sum_i e_i f_i$ has covariance $P_n(fg)/a_n$. The intersection class is VC, so the localized empirical inequality yields
\[
 \sup_{f,g}|(P_n-P)(fg)|/a_n=O_P(r_n^{-1}).
\]
Equation~\eqref{eq:marked} therefore implies uniform convergence of conditional covariances and canonical squared distances to their $\nu$ counterparts. Conditional finite-dimensional convergence follows by Gaussianity. The empirical envelope mass divided by $a_n$ is bounded in probability; the VC covering bound in the conditional canonical metric is consequently polynomial, with constants bounded in probability. For pairs with limiting distance at most $\delta$, the empirical distance is at most $\delta+o_P(1)$ uniformly. The Gaussian entropy bound for increments then gives conditional asymptotic equicontinuity, since $\int_0^\delta\sqrt{\log(C/u)}\,du\to0$. This proves joint conditional convergence of the two elementary processes on the truncated compact.
\paragraph{Step 4: Influence integrals and removal of truncation.}
On this compact interval the normalized empirical risk $\widehat H/a_n$ and marked distribution increments converge uniformly to their population limits, by the localized VC bound and \eqref{eq:marked}. The risk is bounded away from zero. The reciprocal risk is monotone, and the normalized marked increments have uniformly bounded variation. The limit integrators are continuous in the radial coordinate, by homogeneity. For the marked multiplier term, integration by parts expresses the integral through its endpoint value and an integral against the reciprocal risk. For the risk multiplier term, use the integrator $(\widehat H/a_n)^{-2}d(\widehat H_1/a_n)$. Uniform convergence of its cumulative mass follows by integration by parts and the uniform convergence of the monotone factors. For both terms, approximate the limiting continuous multiplier paths by radial step functions on a common partition. The approximation error is bounded by their radial modulus of continuity times the uniform variation bound. Conditional equicontinuity and continuity of the limiting semimetrics on the compact justify this approximation uniformly in $q$. Here the exact scaling is $r_nL_n^*(\widehat\xi_q)=r_n^{-1}\sum_i e_i a_n\widehat\xi_i(q)$, so the elementary multiplier process indeed enters the two integrals with denominators $\widehat H/a_n$. Thus the truncated integrals converge conditionally to the corresponding integrals of $V$.

For the omitted interval $(0,\epsilon]$, repeat the probability-band argument with initial risk $b_\epsilon=P(W(\one)\ge\epsilon)$. The conditional expected supremum after global scaling is bounded, on events of probability tending to one for fixed $\epsilon$, by $C\sqrt{a_n/b_\epsilon}$. Local homogeneity gives $b_\epsilon/a_n\to\epsilon^{-\kappa}$. Hence the omitted contribution vanishes in the successive limits $n\to\infty$ and $\epsilon\downarrow0$. The same bound for the limiting Gaussian integrals follows from the VC entropy bound with the limiting measure on each probability band. This identifies the compact limit as $V(\xi_q)$. Relative consistency, normalization at $\one$ and Step 2 now yield the asserted weighted conditional convergence by the converging-together argument.
\paragraph{Step 5: Simultaneous inference.}
The weighted supremum is a Lipschitz functional of the weighted process. Its conditional distribution therefore converges weakly in probability to that of $\|\mathbb G\|_\tau$. Under the stated quantile regularity, the conditional quantile converges in probability to the target quantile. If simulated quantiles are used, the number of independent multiplier draws must tend to infinity; conditional empirical distribution consistency then gives the same conclusion. With $\widehat r_n/r_n\to_P1$, the bands
\[
 \widehat F^\circ(q)\ \pm\ \widehat c_{1-\zeta}\|q\|^\tau/\widehat r_n
\]
have limiting simultaneous coverage $1-\zeta$ for $F_n^\circ$, where $0<\zeta<1$ and $\widehat c_{1-\zeta}$ is the conditional $(1-\zeta)$-quantile, and also for $F^\circ$ under negligible weighted bias. Intersecting each interval with $[0,1]$ preserves the coverage event. This proof concerns oracle thresholds only.
\begingroup\small
\section*{Discussion}
Joint-tail regular variation allows arbitrary slowly varying factors and no second-order bias rate for the finite-threshold target. Corollary~\ref{cor:secondorder} gives the shifted Gaussian limit under a separate second-order condition. Trimming restricts the observable domain; weighting determines the topology. Neither a Gaussian limit for the ordinary undamped tail-index functional under strong censoring nor validity at general random marginal thresholds follows. Paired finite-grid experiments demonstrate directional domain gains, but also finite-sample bias of zero completion outside the retained domain. The insurance analysis is exploratory. The statistical application to a common joint-tail exponent and extreme quantile surfaces is developed in the companion manuscript \cite{quantilecomp}, which uses the present compact Gaussian and multiplier limits.
\section*{Data and code availability}
The source archive is \href{https://www.datalumos.org/datalumos/project/218442/version/V2/view}{DataLumos V2} \cite{nfip} (ICPSR, University of Michigan; \url{https://www.icpsr.umich.edu/sites/datalumos/home}), subject to its terms of use. The \href{https://catalog.data.gov/dataset/fima-nfip-redacted-claims-openfema}{U.S. government data catalog} documents the original OpenFEMA dataset, not our snapshot. The ancillary files contain the extraction script and audit, numerical scripts and outputs. The six-column cohort can be reconstructed from \texttt{FimaNfipClaims.csv} in V2; no record-level data are redistributed.

\section*{Statement on AI use}
The author used ChatGPT (OpenAI) to assist with bibliographic research, manuscript drafting and revision, mathematical derivations and proof review, simulation and data-processing code, and \LaTeX{} formatting. The author assumes full responsibility for the mathematical content, numerical results, originality and scientific integrity of the work.

\endgroup
\end{document}